\documentclass[12pt]{amsart}
\usepackage{amssymb}
\usepackage[a4paper,margin=25mm]{geometry}
\newtheorem{theorem}{Theorem}
\newtheorem{lemma}[theorem]{Lemma}
\newcommand{\C}{\mathbb C}
\newcommand{\B}{B_*}
\newcommand{\norm}[1]{\lVert#1\rVert}
\newcommand{\abs}[1]{\lvert#1\rvert}
\newcommand{\ip}[2]{\langle#1,#2\rangle}
\renewcommand{\Re}{\operatorname{Re}}
\renewcommand{\Im}{\operatorname{Im}}
\DeclareMathOperator{\vol}{vol}

\title{The minimal ball in $\C^3$ is a Lu Qi-Keng domain}
\author{Nikolai Nikolov}

\thanks{The author was partially supported by the Bulgarian National
Science Fund, Ministry of Education and Science of Bulgaria under
contract KP-06-N82/6.}
\address{Institute of Mathematics and Informatics, Bulgarian Academy of
Sciences, Acad. G. Bonchev 8, 1113 Sofia, Bulgaria}
\address{Faculty of Information Sciences, State University of Library
Studies and Information Technologies, Shipchenski prohod 69A, 1574
Sofia, Bulgaria}
\email{nik@math.bas.bg}

\begin{document}
\begin{abstract}
It is shown that the Bergman kernel of the minimal ball in $\C^3$ has no
zeros.
\end{abstract}
\maketitle

Recall that a domain $D\subset\C^n$ is called a Lu Qi-Keng domain if its
Bergman kernel $K_D$ has no zeros in $D\times D$.

For $z,w\in\C^n$ put $z\cdot w=\sum_{j=1}^n z_jw_j$ and
$\ip{z}{w}=z\cdot\overline w$. The minimal ball in $\C^n$ is given by
$$\B^{(n)}=\{z\in\C^n:\norm z^2+\abs{z\cdot z}<1\}.$$
The disc $\B^{(1)}$ is a Lu Qi-Keng domain, as is $\B^{(2)}$ (see, e.g.,
\cite[Example 3.1.14]{JP1}).

Using the formula for $K_{\B^{(n)}}$ in \cite[p.~916]{OPY}, Pflug and
Youssfi \cite[Lemma 1.2]{PY} show that $\B^{(n)}$ is not a Lu Qi-Keng
domain for $n\geq4$. In \cite[p.~244]{PY} they ask what happens for
$n=3$ (see also \cite[Problem 3.5]{JP1} and \cite[Problem 12.5]{JP2}).

\begin{theorem}\label{thm}
The minimal ball $\B^{(3)}$ is a Lu Qi-Keng domain.
\end{theorem}

To prove Theorem~\ref{thm}, we shall need the following lemma.

\begin{lemma}\label{lem}
Let $z,w\in\B^{(n)}$, $s=\ip{z}{w}$ and $t^2=(z\cdot z)
\overline{(w\cdot w)}$. Then
$$(\Re s)^2+2\abs{\Im t}<1.$$
\end{lemma}
\begin{proof}
Put $a=\norm z$, $b=\norm w$ and $r=ab$. Applying the
Cauchy--Schwarz inequality twice, we obtain
\begin{equation}\label{e1}
\abs s+\abs t\leq r+\abs t\leq
\sqrt{\bigl(a^2+\abs{z\cdot z}\bigr)
\bigl(b^2+\abs{w\cdot w}\bigr)}<1.
\end{equation}
Then
$$\begin{aligned}
4r^2(\Im t)^2
&=2r^2(\abs t^2-\Re t^2)\\
&=\abs{(bz+aw)\cdot(bz-aw)}^2
-(b^2\abs{z\cdot z}-a^2\abs{w\cdot w})^2\\
&\leq\norm{bz+aw}^2\norm{bz-aw}^2=4r^2\bigl(r^2-(\Re s)^2\bigr).
\end{aligned}$$
Since $s=t=0$ whenever $r=0$, the above estimate and \eqref{e1} give
$$(\Re s)^2+(\Im t)^2\leq r^2<(1-\abs{\Im t})^2,$$
which proves the lemma.
\end{proof}

\begin{proof}[Proof of Theorem~\ref{thm}]
Let $z,w,s,t$ be as in Lemma~\ref{lem} and put $p=1-s$. For $n=3$ the
formula in \cite[p.~916]{OPY} becomes
\begin{equation}\label{e2}
K_{\B^{(3)}}(z,w)=\frac{6p(p^2+t^2)-(p^2-t^2)(3p^2+t^2)}
{3\vol\B^{(3)}(p^2-t^2)^4}.
\end{equation}
By \eqref{e1}, $\abs t<1-\abs s\leq\abs p$. Hence $q=t/p$ belongs to
the unit disc.

Suppose that $K_{\B^{(3)}}(z,w)=0$. Substituting $t=pq$ in
\eqref{e2} and cancelling $p^3$, we get
\begin{equation}\label{e3}
p=\frac{6(1+q^2)}{(1-q^2)(3+q^2)}=\frac{3}{1-q^2}-\frac{3}{3+q^2}.
\end{equation}
Write $q=c+id$ and $p=u+iv$. Since $\abs s<1$, we have $0<u<2$.
Changing the sign of $t$ if necessary, we may assume that $0<d<1$
(by \eqref{e3}, $d\ne0$). Taking imaginary parts in \eqref{e3} and
multiplying by $c$, we get
$$cv=6c^2d\left(\frac{1}{\abs{1-q^2}^2}
+\frac{1}{\abs{3+q^2}^2}\right)\geq0.$$
Then
$$\begin{aligned}
(1+d)(u+cv)&>(1-c^2+d^2)u+2cdv
=\Re\bigl((1-q^2)p\bigr)\\
&=6-12\Re\frac{1}{3+q^2}\geq6-\frac{12}{3-d^2}>2(1-d^2).
\end{aligned}$$
Hence $u+cv>2(1-d)$, and so
$$2\Im t=2du+2cv\geq u(2d+cv)>u(2-u)=1-(\Re s)^2,$$
a contradiction to Lemma~\ref{lem}.
\end{proof}

\noindent\textbf{AI use.} The author used GPT-6.3 Astra (OpenAI) in
developing the proofs and takes full responsibility for the manuscript.

\end{document}